\documentclass[11pt]{amsart}

\usepackage[utf8]{inputenc}
\usepackage[T1]{fontenc}
\usepackage{lmodern}
\usepackage{fullpage} 

\usepackage{amsmath, amsthm, amsfonts}
\usepackage{mathtools}

\usepackage[hidelinks]{hyperref}

\usepackage{xcolor}

\newtheorem{theorem}{Theorem}[section]
\newtheorem{proposition}[theorem]{Proposition}

\newtheorem{corollary}[theorem]{Corollary}

\theoremstyle{remark}

\numberwithin{equation}{section} % To include the number of section

\title[On a rank-one Dunkl framework for a discrete laplacian]{On a rank-one Dunkl framework for a discrete laplacian}
\author[A. Arenas-G\'omez]{Alberto Arenas-G\'omez}
\address{Departamento de Matem\'aticas y Computaci\'on, Universidad de La Rioja, Calle Madre de Dios 53, 26006 Logro\~no, Spain}
\email{alberto.arenas@unirioja.es}
\author[E. Labarga-Varona]{Edgar Labarga-Varona}
\address{Departamento de Matem\'aticas y Computaci\'on, Universidad de La Rioja, Calle Madre de Dios 53, 26006 Logro\~no, Spain}
\email{edgar.labarga@unirioja.es}
\thanks{Corresponding author: Edgar Labarga-Varona.}
\begin{document}

\maketitle

%\tableofcontents

\begin{abstract}
We develop a harmonic analysis framework associated with a rank-one discrete Dunkl laplacian on $\mathbb{Z}$. For every parameter $k>-1/2$, we construct an intertwining operator relating the discrete Dunkl operators to the ordinary forward and backward difference operators. The associated discrete Dunkl kernel is explicitly expressed in terms of Jacobi polynomials. For $-1/2<k<1/2$, we establish orthogonality and completeness with respect to an explicit measure on $\mathbb{T}$, allowing us to introduce a discrete Dunkl-Fourier transform.
\end{abstract}

%----------
\section{Introduction}
%----------

Dunkl theory is a generalization of classical harmonic analysis involving special functions and root systems. It was introduced by C.~F.~Dunkl in \cite{Dunkl1} and \cite{Dunkl2}. For a exposition of the theory see, for example, \cite{Rosler} and \cite{Anker}. We review here some parts of the theory in order to put our work into context.

In the case of the reflection group $\mathbb{Z}_{2}$, the (rational) Dunkl operator associated with the multiplicity parameter $k\in\mathbb{C}$ is defined by
\begin{equation*}
T_{k} f(x) = f'(x) + k \frac{f(x)-f(-x)}{x}.
\end{equation*}
Composition gives the Dunkl laplacian; that is,
\begin{equation*}
\Delta_{k} f(x) = T_{k}^{2} f(x) = f''(x) + \frac{2k}{x} f'(x) - k\frac{f(x)-f(-x)}{x^{2}}.
\end{equation*}
For appropriate $k$, the Dunkl kernel is defined via the Dunkl intertwining operator and it gives the Dunkl-Fourier transform, a generalization of the classical Fourier transform on $\mathbb{R}$, which corresponds to the case $k=0$.

In the classical discrete analysis, the forward and backward differences
\begin{equation*}
D f(n) = f(n+1) - f(n)\qquad\text{and}\qquad \widetilde{D} f(n) = f(n) - f(n-1)
\end{equation*}
define the classical discrete laplacian
\begin{equation*}
\Lambda f(n) = f(n+1) - 2f(n) + f(n-1)
\end{equation*}
on $\mathbb{Z}$.

Harmonic analysis in discrete settings has its roots in the 1920s. However, it seems to have only received considerable attention over the last few decades. Pioneering contributions were due to J. Bourgain, E. M. Stein, S. Wainger, and A. Magyar (\cite{Bourgain1,Bourgain2,SteinWaingerI,SteinWaingerII,SteinWaingerIII,SteinWaingerIV}, and \cite{MagyarSteinWainger}). In recent years, harmonic analysis associated with discrete laplacians and orthogonal polynomials has undergone significant development (\cite{CiaurriGillespieRoncalTorreaVarona,CiaurriRoncalStingaTorreaVarona,BetancorCastroFarinaRodriguezMesa,Arenas1,Arenas2,Arenas3,Arenas4,AbadiasLeon}, and \cite{Ciaurri}).

Our aim is to introduce a discrete Dunkl laplacian that provides a framework for the development of harmonic analysis in this new setting.

For $k\in\mathbb{C}$, we define the discrete Dunkl difference-reflection operators by
\begin{equation*}
\mathcal{T}_{k} f(n) = D f(n) + k\frac{f(n+1)-f(-n)}{n+1/2}
\end{equation*}
and
\begin{equation*}
\widetilde{\mathcal{T}}_{k} f(n) = \widetilde{D} f(n) + k\frac{f(n-1)-f(-n)}{n-1/2},
\end{equation*}
where $f$ is an arbitrary complex-valued function on $\mathbb{Z}$. In particular, they are $D$ and $\widetilde{D}$ for $k=0$.

Observe that both $\mathcal{T}_{k}$ and $\widetilde{\mathcal{T}}_{k}$ preserve the polynomial algebra $\mathbb{C}[\mathbb{Z}]$. In addition, for $k>-1/2$, both operators lower the degree (by at least one) of every non-constant polynomial.

We also define $S f(n) = f(n+1)$, $R f(n) = f(-n)$,
\begin{equation*}
U = I + \mathcal{T}_{k},\qquad\text{and}\qquad\widetilde{U} = I - \widetilde{\mathcal{T}}_{k}.
\end{equation*}
We will write $k_{n} = k/(n+1/2)$ for all $n\in\mathbb{Z}$, so that
\begin{equation}\label{eq_Uoperator}
U f(n) = (1+k_{n})f(n+1) - k_{n} f(-n).
\end{equation}

The definition of a unique laplacian relies on the commutativity of $\mathcal{T}_{k}$ and $\widetilde{\mathcal{T}}_{k}$.
\begin{proposition}\label{proposition_commutativity}
For all complex-valued functions on $\mathbb{Z}$, $\widetilde{U}=U^{-1}=RUR$. Therefore, $\mathcal{T}_{k}\widetilde{\mathcal{T}}_{k} =\widetilde{\mathcal{T}}_{k}\mathcal{T}_{k}$.
\end{proposition}
\begin{proof}
Note that $k_{-n}=-k_{n-1}$. From \eqref{eq_Uoperator}, we directly obtain $\widetilde{U} = R U R$. We show now that $(UR)^{2}=I$. The operator $UR$ acts on
\begin{equation*}
(f(0),f(-1),f(1),f(-2),f(2), f(-3),\dots)^{T}
\end{equation*}
through the infinite matrix
\begin{equation*}
\begin{pmatrix}
M_{0} & 0 & 0 & \dots & 0\\
0 & M_{1} & 0 & \dots & 0\\
0 & 0 & M_{2} & \dots & 0\\
\vdots & \vdots & \vdots & \ddots & \vdots
\end{pmatrix},
\end{equation*}
where the diagonal blocks
\begin{equation*}
M_{n} = \begin{pmatrix}
-k_{n} & 1+k_{n}\\
1-k_{n} & k_{n}
\end{pmatrix}
\end{equation*}
satisfy $M_{n}^{2}=I$. Then, $(UR)^{2}=I$, or $U\widetilde{U}=I$. Conjugation by $R$ gives $\widetilde{U}U=I$. Therefore $\widetilde{U}=U^{-1}$. The commutation of $U$ and $\widetilde{U}$ gives the commutativity for $\mathcal{T}_{k}$ and $\widetilde{\mathcal{T}}$.
\end{proof}

We define the discrete Dunkl laplacian in this setting by $\Lambda_{k} = \mathcal{T}_{k}\widetilde{\mathcal{T}}_{k}$. We can see from direct computation that
\begin{align*}
\Lambda_{k} f(n) &= U f(n) + U^{-1} f(n) - 2 f(n) \\&= \Lambda f(n) -k \left(\frac{f(-n)-f(n+1)}{n+1/2}+\frac{f(n-1)-f(-n)}{n-1/2}\right).
\end{align*}

In \cite{Extremiana}, a kind of discrete Dunkl laplacian was defined within a completely different framework not directly related to harmonic analysis. We believe that our approach, in contrast, is more suitable to highlight the connections between the continuous and discrete Dunkl theories and to provide a natural setting for further developments in discrete harmonic analysis, which we are currently addressing in forthcoming work. These include heat and Poisson kernel bounds in weighted Lebesgue spaces $\ell^{p}$, maximal operators, fractional powers of $\Lambda_{k}$, Riesz transforms, and Littlewood-Paley-Stein functions (see  \cite{CiaurriGillespieRoncalTorreaVarona} for the $\Lambda$ case, and \cite{BetancorCastroFarinaRodriguezMesa} and \cite{Arenas1,Arenas3,Arenas4} in the ultraspherical and Jacobi settings, respectively). In this connection, \'{A}. P. Horv\'{a}th \cite{Horvath}, following the approach developed in \cite{Arenas1}, studied the discrete heat semigroup associated with Jacobi-Dunkl polynomials.

For $-1/2< k <1/2$ and $n\in\mathbb{Z}$, we consider the weight
\begin{equation}\label{eq_Weight}
w_{k}(n) = \frac{\Gamma(|n|+k+1/2)}{\Gamma(|n|-k+1/2)}.
\end{equation}
It will be convenient to normalize it so that
\begin{equation*}
W_{k}(n) = \frac{w_{k}(n)}{w_{k}(0)} = \frac{(k+1/2)_{|n|}}{(-k+1/2)_{|n|}},
\end{equation*}
where $(a)_{b} = \Gamma(a+b)/\Gamma(a) = a(a+1)(a+2)\dots(a+b-1)$ stands for the Pochhammer symbol; $(a)_{0}=1$.

We have that $W_{k}(n)>0$, $W_{k}(0)=1$, $W_{k}(-n)=W_{k}(n)$, and
\begin{equation}\label{eq_Wquotient}
\frac{W_{k}(n+1)}{W_{k}(n)} = \frac{n+k+1/2}{n-k+1/2} = \frac{1+k_{n}}{1-k_{n}},\quad n\in\mathbb{Z}.
\end{equation}
The gamma asymptotic gives
\begin{equation*}
W_{k}(n) \sim\frac{\Gamma(1/2-k)}{\Gamma(1/2+k)} |n|^{2k}
\end{equation*}
as $|n|$ tends to infinity. This behaviour agrees with the rank-one Dunkl continuous case.

For $1\leq p <\infty$, the weighted Lebesgue space $\ell^{p}(\mathbb{Z},W_{k})$ is defined in the usual way with the norm
\begin{equation*}
\| f\|_{\ell^{p}(\mathbb{Z},W_{k})}^{p} = \sum_{n\in\mathbb{Z}} |f(n)|^{p} W_{k}(n).
\end{equation*}
For $p=\infty$, we consider the supremum norm.

The case $p=2$ induces a Hilbert-space structure where
\begin{equation*}
\langle f, g\rangle_{\ell^{2}(\mathbb{Z},W_{k})} = \sum_{n\in\mathbb{Z}} f(n)\overline{g(n)} W_{k}(n)
\end{equation*}
is an inner product.

We now gather some important properties of $\Lambda_{k}$ related to the space $\ell^{2}(\mathbb{Z},W_{k})$.

\begin{proposition}\label{proposition_Uunitary}
Let $-1/2< k <1/2$. The operator $U$ is unitary on $\ell^{2}(\mathbb{Z},W_{k})$, the adjoint operator $\mathcal{T}_{k}^{*}$ is $-\widetilde{\mathcal{T}}_{k}$, and $\Lambda_{k}$ is bounded, self-adjoint and non-positive.
\end{proposition}
\begin{proof}
We prove that $UR$ is unitary on $\ell^{2}(\mathbb{Z},W_{k})$. Since the reflection $R$ is also unitary and $R^{2}=I$, $U$ will be unitary. In Proposition~\ref{proposition_commutativity} we showed that
\begin{equation*}
\begin{pmatrix}
UR f(n)\\
UR f(-n-1)
\end{pmatrix} = M_{n}\begin{pmatrix}
f(n)\\
f(-n-1)
\end{pmatrix}
\end{equation*}
for $n\geq 0$. Using \eqref{eq_Wquotient}, we see that
\begin{equation*}
\begin{pmatrix}
UR f(n)\sqrt{W_{k}(n)}\\
UR f(-n-1)\sqrt{W_{k}(n+1)}
\end{pmatrix} = N_{n}\begin{pmatrix}
f(n)\sqrt{W_{k}(n)}\\
f(-n-1)\sqrt{W_{k}(n+1)}
\end{pmatrix},
\end{equation*}
where
\begin{equation*}
N_{n} = \begin{pmatrix}
-k_{n} & \sqrt{1-k_{n}^{2}}\\
\sqrt{1-k_{n}^{2}} & k_{n}
\end{pmatrix},\qquad n\geq 0.
\end{equation*}
These matrices are orthogonal involutions, so $UR$ is an isometry on $\ell^{2}(\mathbb{Z},W_{k})$. Since $(UR)^{2}=I$, it is also surjective. Then, $UR$ is unitary.

By Proposition~\ref{proposition_commutativity}, $\widetilde{U}=U^{-1}$, so the remaining properties can be deduced easily by writing $\mathcal{T}_{k}$, $\widetilde{\mathcal{T}}_{k}$, and $\Lambda_{k}$ in terms of $U$.
\end{proof}
%\textcolor{red}{It is worth pointing out that, with the ordering and normalization used in the preceding proof, the factorization $U=(UR)R$ coincides with the factorization of a CMV matrix whose Verblunsky coefficients are $a_{2n}=-k_n$ and $a_{2n+1}=0$, $n\geq 0$. These are precisely the coefficients of a particular familyof Jacobi polynomials on the unit circle (see \cite[eq. (6.2)]{DerevyaginVinetZhedanov}, taking $\xi=k-1/2$ and $\eta=-k-1/2$).}

Note that the restriction $-1/2<k<1/2$ is intrinsic to the existence of a strictly positive diagonal weight on the full integer lattice where $\widetilde{\mathcal{T}}_{k}=-\mathcal{T}_{k}^{*}$. Indeed, suppose a positive weight $w$ satisfying
\begin{equation*}
\langle\mathcal{T}_{k} f, g\rangle_{\ell^{2}(\mathbb{Z},w)} = -\langle f, \widetilde{\mathcal{T}}_{k} g\rangle_{\ell^{2}(\mathbb{Z},w)}
\end{equation*}
for all $f,g\in c_{00}$, the space of all finitely supported sequences.

Taking $f(n)=g(n)=\delta_{0n}$, the Kronecker delta function, we obtain
\begin{equation*}
(1+2k)w(0) = (1+2\bar{k})w(0),
\end{equation*}
which implies that $k$ is real.

Furthermore, taking $f(n)=\delta_{n1}$ and $g(n)=\delta_{n0}$,
\begin{equation*}
(1+2k)w(0) = (1-2k)w(1).
\end{equation*}
Thus, $-1/2<k<1/2$.

Conversely, Proposition~\ref{proposition_Uunitary} establishes the existence of such a weight for that range. So the restriction is both necessary and sufficient.

%----------
\section{The discrete intertwining operator}
%----------

For $l\geq 0$, consider the polynomials on $\mathbb{Z}$
\begin{align*}
p_{l}(n) = \prod_{j=-l}^{l-1} (n+j), && \tilde{p}_{l}(n) = \prod_{j=-l+1}^{l} (n+j),
\end{align*}
and
\begin{equation*}
q_{l}(n) = \prod_{j=-l}^{l} (n+j) = n\prod_{j=1}^{l} (n^{2} - j^{2}).
\end{equation*}
We interpret $p_{0}(n)=\tilde{p}_{0}(n)=1$ and $q_{0}(n)=n$. These polynomials satisfy the following symmetry relations
\begin{align*}
p_{l}(n) = p_{l}(1-n); && \tilde{p}_{l}(n) = \tilde{p}_{l}(-1-n); && q_{l}(n) = -q_{l}(-n)
\end{align*}
for all $l\geq 0$. In addition,
\begin{equation*}
\tilde{p}_{l}(n) = p_{l}(n+1),\qquad l\geq 0,
\end{equation*}
and
\begin{equation}\label{eq_tildep-p-q}
\tilde{p}_{l}(n) - p_{l}(n) = 2l q_{l-1}(n),\qquad l\geq 1.
\end{equation}
They interact with the operators $\mathcal{T}_{k}$, $\widetilde{\mathcal{T}}_{k}$, $D$, and $\widetilde{D}$ in the following manner:
\begin{equation}\label{eq_Tsonps}
\mathcal{T}_{k} p_{l}  = D p_{l}= 2 l q_{l-1}, \qquad \widetilde{\mathcal{T}}_{k} \tilde{p}_{l} = \widetilde{D} \tilde{p}_{l} = 2l q_{l-1},\qquad l\geq 1;
\end{equation}
for $l=0$ the operators annihilate the constant. Also,
\begin{equation}\label{eq_DTonq}
D q_{l} = (2l+1)\tilde{p}_{l},\qquad \mathcal{T}_{k} q_{l} = (2l+2k+1) \tilde{p}_{l},\qquad l\geq 0,
\end{equation}
and
\begin{equation}\label{eq_DtildeTtildeonq}
\widetilde{D} q_{l} = (2l+1) p_{l},\qquad \widetilde{\mathcal{T}}_{k} q_{l} = (2l+2k+1) p_{l},\qquad l\geq 0.
\end{equation}

We also set $d_{0}=1$ and
\begin{equation*}
d_{l} = \frac{(1/2)_{l}}{(k+1/2)_{l}},
\end{equation*}
It turns out that
\begin{equation*}
\frac{d_{l+1}}{d_{l}} = \frac{2l+1}{2l+2k+1},\qquad l\geq 0.
\end{equation*}

The main result of this section is the existence of a discrete Dunkl intertwining operator $\mathcal{V}_{k}$ that we first define on $\mathbb{C}[\mathbb{Z}]$.

\begin{proposition}\label{proposition_polynomialintertwiningoperator}
Let $k>-1/2$. On the polynomial algebra $\mathbb{C}[\mathbb{Z}]$ there is an invertible linear operator $\mathcal{V}_{k}$ defined by
\begin{equation}\label{eq_propertiesVpq}
\mathcal{V}_{k} p_{l} = d_{l} p_{l}\qquad\text{and}\qquad \mathcal{V}_{k} q_{l} = d_{l+1} q_{l},\qquad l\geq 0.
\end{equation}
It satisfies
\begin{equation}\label{eq_propertyVtildep}
\mathcal{V}_{k} \tilde{p}_{l} = d_{l} \tilde{p}_{l},\qquad l\geq 0,
\end{equation}
and
\begin{align*}
&&\mathcal{T}_{k}\mathcal{V}_{k} p = \mathcal{V}_{k}D p; && \widetilde{\mathcal{T}}_{k}\mathcal{V}_{k} p = \mathcal{V}_{k}\widetilde{D} p; && \mathcal{V}_{k} p(0) = p(0).
\end{align*}
\end{proposition}

\begin{proof}
The polynomials $p_{l}$ and $q_{l}$ are monic and form a basis of $\mathbb{C}[\mathbb{Z}]$. Invertibility is an immediate consequence of $d_{l}>0$. Property \eqref{eq_propertyVtildep} follows from \eqref{eq_propertiesVpq} and \eqref{eq_tildep-p-q}. Identities in \eqref{eq_Tsonps} and \eqref{eq_propertiesVpq} give $\mathcal{T}_{k}\mathcal{V}_{k} p_{l} = \mathcal{V}_{k}D p_{l}$ for all $l\geq 0$. By \eqref{eq_DTonq}, \eqref{eq_propertiesVpq}, and \eqref{eq_propertyVtildep}, we have $\mathcal{T}_{k}\mathcal{V}_{k} q_{l} = \mathcal{V}_{k} D q_{l}$, $l\geq 0$. Thus, $\mathcal{T}_{k}\mathcal{V}_{k} p = \mathcal{V}_{k} D p$ for every $p\in\mathbb{C}[\mathbb{Z}]$.

The identity $\widetilde{\mathcal{T}}_{k}\mathcal{V}_{k} p = \mathcal{V}_{k}\widetilde{D} p$ follows in a similar way using \eqref{eq_Tsonps}, \eqref{eq_DtildeTtildeonq}, \eqref{eq_propertiesVpq}, and \eqref{eq_propertyVtildep}.

Finally, the normalization of $\mathcal{V}_{k}$ follows from the corresponding one on $p_{l}$ and $q_{l}$, $l\geq 0$.
\end{proof}

We now extend the intertwining operator $\mathcal{V}_{k}$ to arbitrary complex sequences.

\begin{theorem}\label{theorem_intertwiningoperator}
Let $k>-1/2$. There is a unique linear operator $\mathcal{V}_{k}:\mathbb{C}^{\mathbb{Z}}\to\mathbb{C}^{\mathbb{Z}}$ satisfying
\begin{align*}
&&\mathcal{T}_{k}\mathcal{V}_{k} f = V_{k}D f; && \widetilde{\mathcal{T}}_{k}\mathcal{V}_{k}f = \mathcal{V}_{k}\widetilde{D}f; && \mathcal{V}_{k} f(0) = f(0).
\end{align*}
It extends the polynomial operator of Proposition~\ref{proposition_polynomialintertwiningoperator} and has the representation
\begin{equation}\label{eq_Vrepresentation}
\mathcal{V}_{k} f(n) = \sum_{m=-|n|}^{|n|} A_{k}(n,m) f(m),
\end{equation}
where $A_{k}(-n,-m)=A_{k}(n,m)$, and
\begin{equation*}
\sum_{m} A_{k}(n,m) = 1.
\end{equation*}
It is invertible on $\mathbb{C}^{\mathbb{Z}}$, commutes with the operator $R$, and
\begin{equation*}
\Lambda_{k}\mathcal{V}_{k} f = \mathcal{V}_{k}\Lambda f.
\end{equation*}

If, in addition, $k\geq 0$, $A_{k}(n,m) \geq 0$ and $\mathcal{V}_{k}$ is positive and a contraction on $\ell^{\infty}(\mathbb{Z})$.
\end{theorem}

\begin{proof}
We set $\mathcal{V}_{k} f(0)=f(0)$ for every $f$ in $\mathbb{C}^{\mathbb{Z}}$. Since $U=I+\mathcal{T}_{k}$ and $U^{-1}=I-\widetilde{\mathcal{T}}_{k}$ (see Proposition~\ref{proposition_commutativity}), the intertwining relations $\mathcal{T}_{k}\mathcal{V}_{k} = V_{k}D$ and $\widetilde{\mathcal{T}}_{k}\mathcal{V}_{k} = \mathcal{V}_{k}\widetilde{D}$ are equivalent to $U\mathcal{V}_{k}=\mathcal{V}_{k}S$ and $U^{-1}\mathcal{V}_{k}=\mathcal{V}_{k}S^{-1}$. By $U^{-1}=RUR$ (Proposition~\ref{proposition_commutativity}), \eqref{eq_Uoperator}, and $k>-1/2$, these identities imply
\begin{equation*}
\mathcal{V}_{k} f(n+1) = \frac{\mathcal{V}_{k} Sf(n) + k_{n} \mathcal{V}_{k} f(-n)}{1+k_{n}}
\end{equation*}
and
\begin{equation*}
\mathcal{V}_{k} f(-n-1) = \frac{\mathcal{V}_{k} S^{-1} f(-n) + k_{n} \mathcal{V}_{k} f(n)}{1+k_{n}}
\end{equation*}
for $n\geq 0$. These define recursively a unique linear map on $\mathbb{C}^{\mathbb{Z}}$ which satisfies $\mathcal{T}_{k}\mathcal{V}_{k} = V_{k}D$ and $\widetilde{\mathcal{T}}_{k}\mathcal{V}_{k} = \mathcal{V}_{k}\widetilde{D}$. In fact, $U\mathcal{V}_{k} f(n)=\mathcal{V}_{k}S f(n)$ holds for $n\in\mathbb{Z}$: considering the second for $S f$ and replacing the first, we obtain, for $n\geq 0$,
\begin{align*}
\mathcal{V}_{k} Sf(-n-1) &= \frac{\mathcal{V}_{k} f(-n) + k_{n} \mathcal{V}_{k} Sf(n)}{1+k_{n}} \\&= (1-k_{n})\mathcal{V}_{k} f(-n) + k_{n} \mathcal{V}_{k} f(n+1).
\end{align*}
This last expression is equal to $U\mathcal{V}_{k} f(-n-1)$ by \eqref{eq_Uoperator}. Thus, $U\mathcal{V}_{k} = \mathcal{V}_{k}S$. Multiplication by $U^{-1}$ and $S^{-1}$ gives $U^{-1}\mathcal{V}_{k}=\mathcal{V}_{k}S^{-1}$. Composition of the two intertwining relations proves $\Lambda_{k}\mathcal{V}_{k} = \mathcal{V}_{k}\Lambda$.

Since the polynomial operator defined in Proposition~\ref{proposition_polynomialintertwiningoperator} satisfies the same recurrence relations and the same normalization at the origin, uniqueness implies that $\mathcal{V}_{k}$ extends the polynomial operator.

Now, from the recurrence relations we establish
\begin{equation}\label{eq_Vrepresentation}
\mathcal{V}_{k} f(n) = \sum_{m=-|n|}^{|n|} A_{k}(n,m) f(m).
\end{equation}
In the following, we define $A_{k}(n,m)=0$ when $|m|>|n|$. The recurrence relations for these coefficients $A_{k}(n,m)$ are
\begin{equation*}
A_{k}(n+1,m) = \frac{A_{k}(n,m-1)+k_{n} A_{k}(-n,m)}{1+k_{n}}
\end{equation*}
and
\begin{equation*}
A_{k}(-n-1,m) = \frac{A_{k}(-n,m+1)+k_{n}A_{k}(n,m)}{1+k_{n}}
\end{equation*}
for $n\geq 0$.

The symmetry property of the coefficients can be proved by induction using the two recurrence relations. This property gives (it is in fact equivalent to) $\mathcal{V}_{k}R=R\mathcal{V}_{k}$.

By \eqref{eq_propertiesVpq}, $\mathcal{V}_{k}1 = 1$. So, the representation yields
\begin{equation*}
\sum_{m} A_{k}(n,m) = 1.
\end{equation*}

Let us prove now the invertibility on $\mathbb{C}^{\mathbb{Z}}$. From the first recurrence relation at $m=-n-1$, we can write
\begin{equation*}
\mathcal{V}_{k} f(n) = A_{k}(n,n) f(n) + \sum_{|m|<|n|} A_{k}(n,m)f(m).
\end{equation*}
In addition, induction and the recurrence relations may be used to prove
\begin{equation*}
A_{k}(n,n) = \prod_{j=0}^{|n|-1} (1+k_{j})^{-1} = \frac{(1/2)_{|n|}}{(k+1/2)_{|n|}}>0.
\end{equation*}
Then, $\mathcal{V}_{k}$ is invertible on $\mathbb{C}^{\mathbb{Z}}$.

If $k\geq 0$, induction and the recurrence relations show $A_{k}(n,m)\geq 0$ because $k_{n}\geq 0$. The contraction property on $\ell^{\infty}(\mathbb{Z})$ is a consequence of this fact
\begin{equation*}
|\mathcal{V}_{k} f(n)| \leq \sum_{m} A_{k}(n,m) |f(m)| \leq \|f\|_{\ell^{\infty}(\mathbb{Z})}.\qedhere
\end{equation*}
\end{proof}

%----------
\section{The discrete Dunkl kernel}
%----------

The purpose of this section is to define the discrete Dunkl kernel by means of the intertwining operator $\mathcal{V}_{k}$ and to show some of its properties. All of this will allow us to define a proper discrete Dunkl-Fourier transform later.

Let $k>-1/2$, $n\in\mathbb{Z}$, and $\theta\in\mathbb{R}$. We define the discrete Dunkl kernel by
\begin{equation*}
\mathcal{E}_{k}(n,\theta) = \mathcal{V}_{k}(e^{i(\cdot)\theta})(n) = \sum_{m=-|n|}^{|n|} A_{k}(n,m) e^{im\theta}.
\end{equation*}

If $k=0$, $\mathcal{V}_{0}=I$ and we have $\mathcal{E}_{0}(n,\theta)=e^{i n \theta}$, the classical exponential function.

The discrete Dunkl kernel is also characterized by being the unique solution of
\begin{equation*}
\begin{cases}
U (\mathcal{E}_{k}(\cdot, \theta))(n) = e^{i\theta} \mathcal{E}_{k}(n,\theta),\\
\mathcal{E}_{k}(0,\theta) = 1.
\end{cases}
\end{equation*}

This equivalent definition follows from Theorem~\ref{theorem_intertwiningoperator}. Indeed, $\mathcal{V}_{k}(e^{i(\cdot)\theta})(0) = e^{i 0 \theta} = 1$. From Theorem~\ref{theorem_intertwiningoperator}, we know that $U\mathcal{V}_{k} = \mathcal{V}_{k}S$. Then,
\begin{equation*}
U(\mathcal{E}_{k}(\cdot,\theta))(n) = U\mathcal{V}_{k}(e^{i(\cdot)\theta})(n) = \mathcal{V}_{k}S(e^{i(\cdot)\theta})(n) = e^{i\theta}\mathcal{V}_{k}(e^{i(\cdot)\theta})(n) = e^{i\theta} \mathcal{E}_{k}(n,\theta).
\end{equation*}

For the uniqueness part, we let $U h = e^{i \theta} h$, $h(0)=1$. Since $\mathcal{V}_{k}$ is invertible, we can take $g=\mathcal{V}_{k}^{-1} h$. Again, by Theorem~\ref{theorem_intertwiningoperator}, $U \mathcal{V}_{k} g = e^{i \theta} \mathcal{V}_{k} g$ is equivalent to $\mathcal{V}_{k}S g = e^{i\theta}\mathcal{V}_{k} g$. Hence, $g(n+1)= e^{i\theta} g(n)$. Taking into account that $g(0)=1$, we deduce that $g(n)= e^{in\theta}$, $n\in\mathbb{Z}$. Finally,
\begin{equation*}
h(n) = \mathcal{V}_{k} g(n) = \mathcal{V}_{k} (e^{i(\cdot)\theta})(n) = \mathcal{E}_{k}(n,\theta).
\end{equation*}

It is now immediate that
\begin{align*}
\mathcal{T}_{k}\mathcal{E}_{k}(\cdot,\theta)(n) = (e^{i\theta} - 1)\mathcal{E}_{k}(n,\theta),\\
\widetilde{\mathcal{T}}_{k}\mathcal{E}_{k}(\cdot,\theta)(n) = (1-e^{-i\theta}) \mathcal{E}_{k}(n,\theta),
\end{align*}
and
\begin{equation*}
-\Lambda_{k}(\mathcal{E}_{k}(\cdot,\theta))(n) = 4\sin^{2}(\theta/2)\mathcal{E}_{k}(n,\theta).
\end{equation*}

For $n\geq 0$, the action of the operators $U$ and $U^{-1}$ gives the recurrence relations
\begin{equation}\label{eq_Erecurrence1}
\mathcal{E}_{k}(n+1,\theta) = \frac{e^{i\theta} \mathcal{E}_{k}(n,\theta) + k_{n} \mathcal{E}_{k}(-n,\theta)}{1+k_{n}}
\end{equation}
and
\begin{equation*}
\mathcal{E}_{k}(-n-1,\theta) = \frac{e^{-i\theta}\mathcal{E}_{k}(-n,\theta) + k_{n}\mathcal{E}_{k}(n,\theta)}{1+k_{n}}.
\end{equation*}

In addition, the properties of the coefficients $A_{k}(n,m)$ show
\begin{align}\label{eq_Eproperties}
&&\mathcal{E}_{k}(n,0) = 1; && \mathcal{E}_{k}(-n,\theta)=\mathcal{E}_{k}(n,-\theta) = \overline{\mathcal{E}_{k}(n,\theta)}.
\end{align}
If $k\geq 0$, $|\mathcal{E}_{k}(n,\theta)|\leq 1$.

We now pursue a simplified expression of the Dunkl kernel. For this, we introduce the polynomials $s_{0}=1$ and
\begin{equation*}
s_{l}(n) = \frac{p_{l}(n) + \tilde{p}_{l}(n)}{2} = n^{2}\prod_{j=1}^{l-1} (n^{2}-j^{2}),\qquad l\geq 1.
\end{equation*}

The hypergeometric representation of the Chebyshev polynomial $\cos(n\theta)$ is
\begin{equation*}
\cos(n\theta) = \sum_{l\geq0} \frac{(-1)^{l}s_{l}(n)}{l!(1/2)_{l}} u^{l},
\end{equation*}
where $u=\sin^{2}(\theta/2)$ (see \cite[eqs. (15.9.5) and (18.5.1)]{NIST}). Differentiation gives the expansion of $\sin(n\theta)$
\begin{equation*}
\sin(n\theta) = \frac{\sin\theta}{2} \sum_{l\geq 0} \frac{(-1)^{l} q_{l}(n)}{l!(1/2)_{l+1}} u^{l}
\end{equation*}
(see \cite[eqs. (15.9.6) and (18.5.2)]{NIST}). Note that both series terminate when $n$ is an integer. Using \eqref{eq_propertiesVpq} and \eqref{eq_propertyVtildep}, we deduce that $\mathcal{V}_{k}(s_{l})(n) = d_{l} s_{l}(n)$. By \eqref{eq_Vrepresentation},
\begin{equation}\label{eq_Eseries}
\mathcal{E}_{k}(n,\theta) = \sum_{l\geq 0} \frac{(-1)^{l} s_{l}(n)}{l! (k+1/2)_{l}} u^{l} + \frac{i\sin\theta}{2} \sum_{l\geq 0} \frac{(-1)^{l} q_{l}(n)}{l! (k+1/2)_{l+1}} u^{l},\qquad n\in\mathbb{Z}.
\end{equation}
We can apply $\mathcal{V}_{k}$ termwise to these expansions by the finite support of $A_{k}(n,\cdot)$.

Let $\alpha=k-1/2$ and $\beta=-k-1/2$, so that $\alpha+\beta=-1$. For $m\geq 0$, let (see \cite[eq. (18.5.7)]{NIST})
\begin{equation*}
\mathcal{J}_{m}(x) = \frac{P_{m}^{(\alpha,\beta)}(x)}{P_{m}^{(\alpha,\beta)}(1)} = \prescript{}{2}F_{1}\left(-m, m; \alpha+1; \frac{1-x}{2}\right),\qquad m\geq 0.
\end{equation*}
where $P_{m}^{(\alpha,\beta)}$ is the Jacobi polynomial of degree $m$ and order $(\alpha,\beta)$ (defined by the finite hypergeometric series when needed). Since $(-n)_{l}(n)_{l} = (-1)^{l} s_{l}(n)$, $l\geq 0$, the first sum in \eqref{eq_Eseries} equals $J_{|n|}(\cos\theta)$. Differentiation with respect to $\theta$ and $s_{l+1}(n)=n q_{l}(n)$ yields the second sum. Therefore, we have just proved the following formula.
\begin{proposition}\label{kernel}
For $k>-1/2$, $n\in\mathbb{Z}\setminus\{0\}$, and $\theta\in\mathbb{R}$,
\begin{equation}\label{eq_EinJ}
\mathcal{E}_{k}(n,\theta) = \mathcal{J}_{|n|}(\cos\theta) + \frac{i\sin\theta}{n} \mathcal{J}_{|n|}'(\cos\theta).
\end{equation}
\end{proposition}

From the derivative of the Jacobi polynomial (see \cite[eq.~(4.21.7)]{Szego}), we may write
\begin{equation*}
\mathcal{E}_{k}(n,\theta) = \frac{P_{n}^{(\alpha,\beta)}(\cos\theta) + i/2 \sin\theta P_{n-1}^{(\alpha+1,\beta+1)}(\cos\theta)}{P_{n}^{(\alpha,\beta)}(1)},\qquad n\geq 1.
\end{equation*}
We note that the expression obtained for the discrete Dunkl kernel coincides with that of the non-symmetric Jacobi polynomials obtained by T. H. Koornwinder and F. Bouzeffour as a limit of the non-symmetric Askey-Wilson polynomials (see \cite[eqs. (7.4) and (7.5)]{KoornwinderBouzeffour}), after taking $\alpha+\beta+1=0$ and normalizing at $z=1$. These polynomials are eigenfunctions of a differential-reflection operator arising from a trigonometric generalization of the Dunkl operator (see \cite[Remark 7.1]{KoornwinderBouzeffour}).

%----------
\section{The discrete Dunkl-Fourier transform}
%----------

In this section we assume that $-1/2< k<1/2$ and we use again the convention of the preceding section $\alpha=k-1/2$ and $\beta=-k-1/2$. For the range of $k$ considered, $\alpha,\beta> -1$ and the Jacobi weight $(1-x)^{\alpha}(1+x)^{\beta}$ will be integrable. Note also that $\alpha+\beta = -1$. We identify the circle $\mathbb{T}$ with the interval $[-\pi,\pi]$ modulo its endpoints.

Let
\begin{equation*}
d\mu_{k}(\theta) = \frac{\cos(\pi k)}{2\pi} |\tan(\theta/2)|^{2k}\,d\theta.
\end{equation*}
This is a probability measure on $[-\pi,\pi]$. Indeed, the change of variables $t=\tan(\theta/2)$ leads to
\begin{equation*}
\int_{-\pi}^{\pi} |\tan(\theta/2)|^{2k}\,d\theta = 4 \int_{0}^{\infty} \frac{t^{2k}}{1+t^{2}}\,dt = \frac{2\pi}{\cos(\pi k)}.
\end{equation*}

For each $f\in L^{1}([-1,1],\nu_{k})$, we have
\begin{equation*}
\int_{-\pi}^{\pi} f(\cos\theta)\, d\mu_{k}(\theta) = \int_{-1}^{1} f(x)\,d\nu_{k}(x),
\end{equation*}
where
\begin{equation*}
d\nu_{k}(x) = \frac{\cos(\pi k)}{\pi} (1-x)^{\alpha}(1+x)^{\beta}\,dx,\qquad -1<x<1.
\end{equation*}

The definition of a discrete Dunkl-Fourier transform relies on an orthonormal family constituted by $\mathcal{E}_{k}(n,\theta)$. In view of the connection established at the end of the preceding section, the orthogonality of the discrete Dunkl kernel also follows from the orthogonality relations for the non-symmetric Jacobi polynomials (see \cite[eq. (7.19)]{KoornwinderBouzeffour}). We give a direct proof below, obtaining the normalization constants in terms of the weight $W_{k}$.

\begin{theorem}
The family $\{\sqrt{W_{k}(n)}\mathcal{E}_{k}(n,\theta)\}$, $n\in\mathbb{Z}$, is an orthonormal basis of $L^{2}(\mathbb{T},\mu_{k})$. In particular,
\begin{equation}\label{eq_Enorm}
\langle\mathcal{E}_{k}(n,\cdot),\mathcal{E}_{k}(m,\cdot)\rangle_{L^{2}(\mathbb{T},\mu_{k})} = \int_{-\pi}^{\pi} \mathcal{E}_{k}(n,\theta)\overline{\mathcal{E}_{k}(m,\theta)}\, d\mu_{k}(\theta) = \frac{\delta_{nm}}{W_{k}(n)}.
\end{equation}
\end{theorem}

\begin{proof}
The Jacobi orthogonality relation gives
\begin{equation*}
\int_{-1}^{1} \mathcal{J}_{n}(x)\mathcal{J}_{m}(x)\,d\nu_{k}(x) = 0
\end{equation*}
for $n\neq m$ non-negative integers. By \cite[eq.~(4.3.3)]{Szego}, the normalization $P_{n}^{(\alpha,\beta)}(1)=(\alpha+1)_{n}/n!$, $n\geq 1$, and the fact that $\pi/\cos(\pi k)= \Gamma(\alpha+1)\Gamma(\beta+1)$, we get
\begin{equation*}
\|\mathcal{J}_{n}\|_{L^{2}((-1,1),\nu_{k})}^{2}  = \int_{-1}^{1} \mathcal{J}_{n}(x)^{2} \,d\nu_{k}(x) = \frac{1}{2 W_{k}(n)},\qquad n\geq 1.
\end{equation*}
Since $P_{0}^{(\alpha,\beta)}$ is identically equal to $1$, then $\mathcal{J}_{0}(x)=1$. Also, $\nu_{k}$ is a probability measure on $[-1,1]$, so $\|\mathcal{J}_{0}\|_{L^{2}([-1,1],\nu_{k})}=1$.

The Jacobi differential equation \cite[eq.~(4.2.1)]{Szego} reads
\begin{equation*}
(1-x^{2})\mathcal{J}_{n}''(x) - (x+2k)\mathcal{J}_{n}'(x) + n^{2}\mathcal{J}_{n}(x) = 0,\qquad n\geq 0
\end{equation*}
or \cite[eq.~(4.2.2)]{Szego}
\begin{equation*}
\frac{d}{dx}((1-(\cdot))^{\alpha+1}(1+(\cdot))^{\beta+1} \mathcal{J}_{n}')(x) + n^{2} (1-x)^{\alpha}(1+x)^{\beta}J_{n}(x) = 0,\qquad n\geq 0.
\end{equation*}
Multiplication by $\mathcal{J}_{m}(x)$ and integration by parts lead to (boundary term vanishes since $\alpha,\beta>-1$)
\begin{equation*}
\int_{-1}^{1} (1-x^{2})\mathcal{J}_{n}'(x)\mathcal{J}_{m}'(x)\,d\nu_{k}(x) = n^{2}\int_{-1}^{1} \mathcal{J}_{n}(x)\mathcal{J}_{m}(x)\,d\nu_{k}(x).
\end{equation*}
Now we use \eqref{eq_EinJ} to compute $\langle\mathcal{E}_{k}(n,\cdot),\mathcal{E}_{k}(m,\cdot)\rangle_{L^{2}(\mathbb{T},\mu_{k})}$. Products between the even and odd parts integrate to zero by symmetry of $\mu_{k}$. Therefore, if $n, m\neq 0$,
\begin{equation*}
\langle\mathcal{E}_{k}(n,\cdot),\mathcal{E}_{k}(m,\cdot)\rangle_{L^{2}(\mathbb{T},\mu_{k})} = \int_{-1}^{1} \mathcal{J}_{|n|}(x) \mathcal{J}_{|m|}(x)\,d\nu_{k}(x) + \frac{1}{nm}\int_{-1}^{1} (1-x^{2})\mathcal{J}_{|n|}'(x)\mathcal{J}_{|m|}'(x)\,d\nu_{k}(x).
\end{equation*}
Assume first that $n, m\neq 0$. For $|n|\neq|m|$ both remaining terms vanish. If $n=m$, both terms are equal to $1/(2W_{k}(n))$. If $n=-m$, the integrals cancel out. The case $n=0$ follows from orthogonality and the fact that $\nu_{k}$ is a probability measure on $[-1,1]$. Hence, \eqref{eq_Enorm} is established.

For completeness, $\mathcal{E}_{k}(0,\theta)$ and the sums $\mathcal{E}_{k}(n,\theta)+\mathcal{E}_{k}(-n,\theta)$ span the polynomials in $\cos\theta$. The differences span $\sin\theta$ times the polynomials in $\cos\theta$ because $\mathcal{J}_{n}'$ has degree $n-1$ and non-zero leading coefficient. Hence, their linear span, which is the linear span of $\mathcal{E}_{k}(n,\theta)$, is the entire space of trigonometric polynomials. It is dense in $L^{2}(\mathbb{T},\mu_{k})$ by the density of continuous functions and the uniform trigonometric approximation.
\end{proof}

We are now in position to define a discrete Dunkl-Fourier transform. Let $\theta\in\mathbb{T}$, and $f\in c_{00}$. We define the discrete Dunkl-Fourier transform by
\begin{equation*}
\mathcal{F}_{k} f(\theta) = \sum_{n\in\mathbb{Z}} f(n)\overline{\mathcal{E}_{k}(n,\theta)} W_{k}(n).
\end{equation*}

For $k=0$, $\mathcal{F}_{0}$ is the classical discrete Fourier transform.

We extend this definition to the space $\ell^{2}(\mathbb{Z},W_{k})$ in the following result.

\begin{theorem}
The mapping $\mathcal{F}_{k}$, initially defined on $c_{00}$, extends uniquely to a unitary isomorphism
\begin{equation*}
\mathcal{F}_{k}:\ell^{2}(\mathbb{Z},W_{k}) \longrightarrow L^{2}(\mathbb{T},\mu_{k}).
\end{equation*}
In addition, we have the Plancherel and inverse identities
\begin{equation*}
\|f\|_{\ell^{2}(\mathbb{Z},W_{k})} = \|\mathcal{F}_{k} f\|_{L^{2}(\mathbb{T},\mu_{k})}
\end{equation*}
and
\begin{equation*}
f(n) = \int_{-\pi}^{\pi} \mathcal{F}_{k} f(\theta) \mathcal{E}_{k}(n,\theta)\,d\mu_{k}(\theta).
\end{equation*}
\end{theorem}

\begin{proof}
Plancherel and inversion formulas hold for $f\in c_{00}$ and are extended by density to $f\in\ell^{2}(\mathbb{Z}, W_{k})$.

For the unitary statement it suffices to prove surjectivity. Note that
\begin{equation*}
\mathcal{F}_{k}\left(\frac{\delta_{n(\cdot)}}{\sqrt{W_{k}(n)}}\right)(\theta) = \overline{\mathcal{E}_{k}(n,\theta)}\sqrt{W_{k}(n)}.
\end{equation*}
Therefore, the range of $\mathcal{F}_{k}$ contains an orthonormal basis and, consequently, it is dense. Since $\mathcal{F}_{k}$ is an isometry, its range is closed. Hence, $\mathcal{F}$ is surjective.
\end{proof}

\begin{corollary}
The identities
\begin{align*}
\mathcal{F}_{k} \mathcal{T}_{k}f(\theta) &= (e^{i\theta}-1)\mathcal{F}_{k} f(\theta);\\
\mathcal{F}_{k} \widetilde{\mathcal{T}}_{k}f(\theta) &= (1-e^{-i\theta})\mathcal{F}_{k} f(\theta);
\end{align*}
and
\begin{equation*}
\mathcal{F}_{k} (-\Lambda_{k}f)(\theta) = 4\sin^{2}(\theta/2)\mathcal{F}_{k} f(\theta)
\end{equation*}
hold in the $L^{2}(\mathbb{T},\mu_{k})$-sense.
\end{corollary}

\begin{proof}
Recall that $\mathcal{T}_{k}=U-I$, $\widetilde{\mathcal{T}}_{k}=I-U^{-1}$, and $\Lambda_{k}=U+U^{-1}-2I$, so the three identities are consequences of
\begin{equation*}
\mathcal{F}_{k}U f(\theta) = e^{i\theta}\mathcal{F}_{k} f(\theta),\qquad f\in\ell^{2}(\mathbb{Z},W_{k}).
\end{equation*}
We prove it for $f\in c_{00}$ because the identity for $f\in\ell^{2}(\mathbb{Z},W_{k})$ follows from a density argument.

For $f\in c_{00}$, we have
\begin{align*}
\mathcal{F}_{k}Uf (\theta) &= \sum_{n\in\mathbb{Z}} U f(n) \overline{E_{k}(n,\theta)} W_{k}(n) \\&= \sum_{n\in\mathbb{Z}} f(n) \overline{U^{-1}(E_{k}(n,\theta))} W_{k}(n) = e^{i\theta} \mathcal{F}_{k}f (\theta).
\end{align*}
In the second identity, we cannot guarantee $E_{k}(n,\theta)\in\ell^{2}(\mathbb{Z}, W_{k})$, but we can truncate this kernel at level $\{|n|\leq N\}$ and use that $f$ is of finite support.
\end{proof}

We observe that the spectrum of $-\Lambda_{k}$ is the interval $[0,4]$. No point of it is an eigenvalue on $\ell^{2}(\mathbb{Z},W_{k})$, as the measure $\mu_{k}$ is absolutely continuous and
\begin{equation*}
\mu_{k}(\{\theta\in\mathbb{T}: 4\sin^{2}(\theta/2) = \lambda\})=0
\end{equation*}
for all $\lambda$ in $[0,4]$.

No positive orthogonality measure giving all the kernel functions non-zero norms exists on $\mathbb{T}$ for $k\geq 1/2$. Indeed, suppose a probability measure $\mu$ on $\mathbb{T}$ made $\mathcal{E}_{k}(0,\theta)$ and $\mathcal{E}_{k}(1,\theta)$ orthogonal. By \eqref{eq_Erecurrence1}, $\mathcal{E}_{k}(1,\theta) = (e^{i\theta}+2k)/(2k+1)$. This implies
\begin{equation*}
\int_{-\pi}^{\pi} e^{i\theta}\,d\mu(\theta) = -2k.
\end{equation*}
The modulus of this integral is at most one. This is impossible for $k>1/2$; if $k=1/2$, $\mu$ would be the Dirac measure $\delta_{\pi}$, with $\mathcal{E}_{k}(1,\theta)=0$.

We conclude this section stating the Hausdorff-Young inequality for $\mathcal{F}_{k}$. Note that we have to restrict the range of $k$ in order to obtain the bound at $p=1$. We denote $p'=p/(p-1)$ the conjugate exponent of $p$ and interpret $p'=\infty$ when $p=1$.

\begin{corollary}
For $0\leq k<1/2$ and $1\leq p\leq 2$,
\begin{equation*}
\|\mathcal{F}_{k} f\|_{L^{p'}(\mathbb{T},\mu_{k})} \leq \|f\|_{\ell^{p}(\mathbb{Z},W_{k})}.
\end{equation*}
\end{corollary}

\begin{proof}
The bound at $p=2$ is Plancherel. The bound at $p=1$ follows from \eqref{eq_Eproperties}. Riesz-Thorin interpolation theorem gives the inequality.
\end{proof}

%----------
\section{Relationships with the continuous Dunkl theory}
%----------

In this last section we establish some connections between the discrete and continuous Dunkl theories.

Let $k>0$ and
\begin{equation*}
d\rho_{k}(t) = c_{k} (1-t)^{k-1}(1+t)^{k}\,dt,\qquad -1<t<1,
\end{equation*}
and $c_{k}=\Gamma(k+1/2)/\sqrt{\pi}\Gamma(k)$. The normalization constant makes $\rho_{k}$ a probability measure. In the case $k=0$, we set $\rho_{0}=\delta_{1}$. The continuous intertwining operator in the rank-one case is
\begin{equation*}
V_{k} f(x) = \int_{-1}^{1} f(xt)\,d\rho_{k}(t).
\end{equation*}

We now exhibit the connection between $V_{k}$ and $\mathcal{V}_{k}$ when $k\geq 0$. To do this, define the probability measure
\begin{equation*}
\rho_{k,n} = \sum_{m=-n}^{n} A_{k}(n,m) \delta_{m/n}
\end{equation*}
for $n\geq 1$. Discrete probability measures of a similar form were considered by M.~R\"{o}sler and M.~Voit \cite[eq. (3.4)]{RoslerVoit} in their study of the positivity of the continuous Dunkl intertwining operator.

\begin{theorem}
Let $k\geq 0$. The probability measure $\rho_{k,n}$ converges weakly to $\rho_{k}$ as $n\to\infty$. In particular, for every continuous $f:\mathbb{R}\to\mathbb{C}$, every lattice step $h>0$, and the sequence $f_{h}(m)=f(hm)$,
\begin{equation*}
\lim_{\substack{h\to0^{+}\\ nh\to x}} \mathcal{V}_{k} f_{h}(n) = V_{k} f(x),\qquad x\in\mathbb{R}.
\end{equation*}
\end{theorem}
\begin{proof}
The case $k=0$ is immediate, so we assume $k>0$ below.

By uniform approximation and because the measures are probability measures, it suffices to show the weak convergence with respect to polynomials. Furthermore, we can focus on polynomials of the form $p(t)=t^{j}$, $j\geq 0$, by linearity. We distinguish two cases according to the parity of $j$. The moments of $\rho_{k}$ are beta-type integrals, so
\begin{equation*}
\int_{-1}^{1} t^{2l}\, d\rho_{k}(t) = d_{l}
\end{equation*}
and
\begin{equation*}
\int_{-1}^{1} t^{2l+1}\, d\rho_{k}(t) = d_{l+1}
\end{equation*}
for all $l\geq 0$.

Let us now analyze the moments of $\rho_{k,n}$. If $j=0$,
\begin{equation*}
\int_{-1}^{1} \, d\rho_{k,n}(t) = 1 = d_{0}.
\end{equation*}
For $j>0$, by definition,
\begin{equation*}
\int_{-1}^{1} t^{j}\, d\rho_{k,n}(t) = \frac{1}{n^{j}} \mathcal{V}_{k}p(n).
\end{equation*}
If $j=2l$, since $p_{l}$ is monic, we can write
\begin{equation*}
n^{2 l} = p_{l}(n) + r(n),
\end{equation*}
where $r(n)$ is a polynomial of degree less than $2l$. Then, applying $\mathcal{V}_{k}$, we get
\begin{equation*}
\mathcal{V}_{k}((\cdot)^{2l})(n) = d_{l} p_{l}(n) + \mathcal{V}_{k} r(n).
\end{equation*}
Since $p_{l}$ is monic and $\mathcal{V}_{k}$ preserves the degree, the leading coefficient of $\mathcal{V}_{k}((\cdot)^{2l})(n)$ is $d_{l}$. Thus,
\begin{equation*}
\lim_{n\to\infty} \int_{-1}^{1} t^{2l}\, d\rho_{k,n}(t) = d_{l}.
\end{equation*}
Similarly,
 \begin{equation*}
\lim_{n\to\infty} \int_{-1}^{1} t^{2l+1}\, d\rho_{k,n}(t) = d_{l+1}.
\end{equation*}
Therefore,
\begin{equation*}
\lim_{n\to\infty} \int_{-1}^{1} p(t)\, d\rho_{k,n}(t) = \int_{-1}^{1} p(t)\, d\rho_{k}(t)
\end{equation*}
for all $p\in\mathbb{C}[(-1,1)]$, as desired.

We now turn to the convergence of $\mathcal{V}_{k}$ to $V_{k}$. From the definition of $\rho_{k,n}$,
\begin{equation*}
\mathcal{V}_{k} f_{h}(n) = \int_{-1}^{1} f(nht)\, d\rho_{k,n}(t),\qquad n\geq1.
\end{equation*}
However, by the symmetry of the coefficients $A_{k}(n,m)$,
\begin{equation*}
\mathcal{V}_{k} f_{h}(n) = \int_{-1}^{1} f(nht)\, d\rho_{k,|n|}(t)
\end{equation*}
for $n\in\mathbb{Z}$, $n\neq 0$.

If $x\neq 0$, $|n|\to\infty$ as $h\to 0^{+}$ and $nh\to x\neq 0$. In addition,
\begin{multline*}
|\mathcal{V}_{k} f_{h}(n) - V_{k} f(x)| \leq \left|\int_{-1}^{1} |f(nht)-f(xt)|\, d\rho_{k,|n|}(t)\right| \\+ \left|\int_{-1}^{1} f(xt) d\rho_{k,|n|}(t) - \int_{-1}^{1} f(xt)\, d\rho_{k}(t)\right|.
\end{multline*}
Note that $f(xt)$ is a continuous function and that $|n|\to\infty$. By the first part of the theorem, the first integral in that second term converges to the second one.

The first term can be controlled by $\sup_{t\in[-1,1]} |f(nht)-f(xt)|$ and it tends to $0$ by uniform continuity on compact sets.

If $x=0$, using the properties of the coefficients $A_{k}(n,m)$, we deduce
\begin{equation*}
|\mathcal{V}_{k} f_{h}(n) - V_{k} f(0)| \leq \sum_{m=-|n|}^{|n|} A_{k}(n,m) |f_{h}(m) - f(0)| \leq \sup_{|y|\leq|nh|} |f(y)-f(0)|.
\end{equation*}
But $nh$ tends to $0$ and $f$ is continuous at $0$, so this last term converges to $0$ too.
\end{proof}

In the continuous Dunkl theory, the Dunkl kernel $E_{k}(x,y)$ is defined by
\begin{equation*}
E_{k}(x,y) = V_{k}(e^{(\cdot)y})(x)
\end{equation*}
and can be written as
\begin{equation*}
E_{k}(x, y) = j_{k-1/2}(ixy) + \frac{xy}{2k+1} j_{k+1/2}(ixy),\qquad k>-1/2,
\end{equation*}
where $j_{a}$ is the normalized spherical Bessel function
\begin{equation*}
j_{a}(z) = \sum_{l\geq 0}\frac{(-1)^{l}}{l!(a+1)_{l}}\left(\frac{z}{2}\right)^{2l},\qquad a> -1.
\end{equation*}

Finally, we prove the relationship between $E_{k}$ and $\mathcal{E}_{k}$. It is worth mentioning that the result holds for $k>-1/2$.

\begin{theorem}
Let $k>-1/2$ and $\xi\in\mathbb{R}$. Then,
\begin{equation*}
\lim_{\substack{h\to0^{+}\\ nh\to x}} \mathcal{E}_{k}(n, h\xi) = E_{k}(x, i\xi).
\end{equation*}
\end{theorem}

\begin{proof}
We will use \eqref{eq_Eseries}. First, note that
\begin{equation*}
\lim_{\substack{h\to0^{+}\\ nh\to x}} h^{2l}s_{l}(n) = x^{2l}.
\end{equation*}
Then,
\begin{equation*}
\lim_{\substack{h\to0^{+}\\ nh\to x}} s_{l}(n) \sin^{2l} \left(\frac{h\xi}{2}\right) = \left(\frac{x\xi}{2}\right)^{2l}.
\end{equation*}
In a similar way,
\begin{equation*}
\lim_{\substack{h\to0^{+}\\ nh\to x}} \frac{\sin(h\xi)}{2} q_{l}(n)\sin^{2l}\left(\frac{h\xi}{2}\right) = \left(\frac{x\xi}{2}\right)^{2l+1}.
\end{equation*}
The definition of the normalized spherical Bessel function yields the result.

A comment on the interchange of limits and sums is in order. We have that
\begin{equation*}
|s_{l}(n)|\leq |n|^{2l}\qquad\text{and}\qquad |q_{l}(n)|\leq |n|^{2l+1}
\end{equation*}
for all $n\in\mathbb{Z}$ and $l\geq 0$. Since $nh\to x$, there exists $M>0$, independent of $h,n$, and $l$, such that for $h$ sufficiently small,
\begin{equation*}
\frac{|nh\xi|}{2}\leq M.
\end{equation*}
We also use $|\sin(h\xi/2)|\leq |h\xi/2|$. Therefore, both majorant series are convergent and we can apply the dominated convergence theorem.
\end{proof}

In view of Proposition \ref{kernel} and the connection with nonsymmetric Jacobi polynomials mentioned there, we note that a corresponding asymptotic formula was given by T.~H.~Koornwinder and F.~Bouzeffour~\cite[eq. (8.2)]{KoornwinderBouzeffour}.
\bigskip

\paragraph{\textbf{Funding:}}
The authors were partially supported by grant PID2024-155593NB-C22 (Mi\-nis\-te\-rio de Cien\-cia e In\-no\-va\-ci\'on - A\-gen\-cia Es\-ta\-tal de In\-ves\-ti\-ga\-ci\-\'on).
\bigskip

%\paragraph{\textbf{Conflicts of Interest:}}
%The authors of this work declare that they have no conflicts of interest.

%%%%%%%%%%%%%%%%%%%%%%%%%%%%%%%%%%%%%%%%%%%%%%%%%%%%%%%%%%%%%

\end{document}